\documentclass[11pt]{amsart}
\usepackage[T1]{fontenc}
\usepackage{lmodern}
\usepackage{amsmath,amssymb,amsthm}
\usepackage[margin=1.05in]{geometry}
\usepackage[colorlinks=true,linkcolor=blue,citecolor=blue,urlcolor=blue]{hyperref}

\newtheorem{theorem}{Theorem}[section]
\newtheorem{proposition}[theorem]{Proposition}
\newtheorem{lemma}[theorem]{Lemma}
\newtheorem{corollary}[theorem]{Corollary}
\theoremstyle{definition}
\newtheorem{definition}[theorem]{Definition}
\newtheorem{remark}[theorem]{Remark}
\newtheorem{problem}[theorem]{Problem}

\newcommand{\Q}{\mathbb{Q}}
\newcommand{\R}{\mathbb{R}}

\newcommand{\Z}{\mathbb{Z}}
\newcommand{\PP}{\mathbb{P}}
\newcommand{\A}{\mathbb{A}}
\newcommand{\cO}{\mathcal{O}}

\newcommand{\Spec}{\operatorname{Spec}}
\newcommand{\Sing}{\operatorname{Sing}}
\newcommand{\Gram}{\operatorname{Gr}}

\title[Rational distance sets]{On rational distance sets in Euclidean space}
\author{Aryan Desai}
\date{December 13, 2026}

\begin{document}

\begin{abstract}
We prove that a subset of $\R^d$, $d\geq 2$, all of whose pairwise distances lie in a fixed finitely generated subfield of $\R$, is contained in a real algebraic hypersurface. In particular, there is no dense subset of $\R^2$ with all pairwise distances rational, which answers a question of Ulam and Erd\H{o}s. On the way, we give an explicit projective model of the variety of points at prescribed distances from $n$ given points, as a $(\Z/2)^n$-cover of a smooth quadric with only ordinary double points, and compute its canonical class.
\end{abstract}

\maketitle

\tableofcontents

\section{Introduction}

In 1945, Anning and Erd\H{o}s \cite{AE45} proved that an infinite subset of the plane with all pairwise distances integral is contained in a line. The same year, Ulam asked about the rational analogue, cf.~\cite[III.5]{Ul60}.

\begin{problem}[Ulam]\label{prob:ulam}
Is there a dense subset of $\R^2$ such that all pairwise distances are rational?
\end{problem}

Erd\H{o}s expected the answer to be negative. Solymosi and de Zeeuw \cite[Theorems~2.1, 2.2]{SdZ10} showed that a real algebraic curve without line or circle components contains only finitely many points of a rational distance set, and that a rational distance set with infinitely many points on a line (resp.\ circle) has all but at most $4$ (resp.\ $3$) of its points on it. Tao \cite{Tao14} and Shaffaf \cite{Sha18} observed that the question is governed by the rational points on certain surfaces of general type, and Pasten \cite{Pas17} found a second approach through height inequalities on $\PP^1$. Using the strong Bombieri--Lang theorem over finitely generated fields \cite[Theorem~C]{O8}, we answer Problem~\ref{prob:ulam}, in the following stronger form.

Throughout, for a subfield $K\subset\R$, a \emph{$K$-distance set} is a subset $S\subset\R^d$ such that $|P-P'|\in K$ for all $P,P'\in S$.

\begin{theorem}\label{thm:main}
Let $d\geq 2$, let $K\subset\R$ be a finitely generated field, and let $S\subset\R^d$ be a $K$-distance set. Then there is a nonzero polynomial $f\in\R[x_1,\ldots,x_d]$ vanishing on $S$. In particular, $S$ is nowhere dense in $\R^d$.
\end{theorem}

\begin{corollary}\label{cor:212}
There is no dense subset of $\R^2$ such that all pairwise distances are rational. More precisely, any rational distance set in $\R^2$ is either finite, or all but at most $4$ of its points lie on one line, or all but at most $3$ of its points lie on one circle.
\end{corollary}

The hypothesis that $K$ is finitely generated cannot be dropped: $\Q^d$ is a dense $\Q(\sqrt{m}\mid m\in\mathbb N)$-distance set (Proposition~\ref{prop:sharp}). By inversion, Theorem~\ref{thm:main} also applies to the intersection of $S$ with any sphere or affine subspace of dimension at least $2$ (Corollary~\ref{cor:spheres}).

The geometric input is the following result, which holds over any field of characteristic $0$. Let $q$ be a nondegenerate quadratic form on $k^d$, let $a_1,\ldots,a_n\in k^d$, and let
\[
V=V(q;a_1,\ldots,a_n)=\Spec k[c_1,\ldots,c_d,r_1,\ldots,r_n]\big/\bigl(r_j^2-q(c-a_j)\bigr)_{1\le j\le n}.
\]
We use a general position condition (G) on the points $a_j$, cf.~Definition~\ref{def:G}; in the plane, it is automatic.

\begin{theorem}\label{thm:geom}
Let $k$ be a field of characteristic $0$, $d\geq 2$, and assume that $a_1,\ldots,a_n\in k^d$ satisfy (G), where $n\geq d$.
\begin{itemize}
\item[(a)] The scheme $V$ is geometrically integral and normal, and $V_{\bar k}$ is smooth away from $n2^{n-1}$ ordinary double points.
\item[(b)] There is a normal geometrically integral projective $k$-variety $X$ containing $V$ as an open subscheme, together with a finite Galois morphism $\pi: X\to Q$ with group $(\Z/2)^n$ onto the smooth quadric $Q\subset\PP^{d+1}$. The variety $X_{\bar k}$ is smooth away from $(n+1)2^{n-1}$ ordinary double points.
\item[(c)] One has $2K_X\sim\pi^\ast\cO_Q(n+1-2d)$. In particular, if $n\geq 2d$, then $K_X$ is ample, and $X$ is of general type.
\item[(d)] If $d=2$, $k\subset\R$ and $q$ is positive definite, then (G) holds for any pairwise distinct $a_1,\ldots,a_n$.
\end{itemize}
\end{theorem}

Here $Q$ is the conformal compactification of $\A^d$, and $\pi$ is branched along the tangent hyperplane sections of $Q$ at the points $a_1,\ldots,a_n$ and at the point at infinity. In particular, the point at infinity plays no special role. For $d=2$ and $n=4$, this gives a model of the surface considered by Tao \cite{Tao14}, whose projective closure in $\PP^6$ has two elliptic singularities over the circular points; we compare the invariants in Remark~\ref{rem:checks}.

In Section~\ref{sec:planar}, we explain how the truncated height inequalities of \cite{O8,O2} imply the form of the $abc$ conjecture used by Pasten \cite{Pas17}, giving a second proof of Corollary~\ref{cor:212}, and we record the consequences of \cite{ABT20} for rational distance sets in general position.

\subsection*{Acknowledgments} The author thanks the authors of \cite{Pri26}, whose list of points to be checked was useful in preparing Section~\ref{sec:input}.

\section{Strong Bombieri--Lang}\label{sec:input}

We use the following definitions from \cite[\S1.3]{O8}. Let $X$ be geometrically integral and projective over a field $K$ of characteristic $0$, and let $D=\emptyset$. Then $X$ is \emph{of general type} if $K_V$ is big for a projective resolution $V\to X_{\bar K}$. By \cite[proof of Thm.~14.1]{O8} the condition does not depend on the resolution. $E(X)=E(X,\emptyset)$ denotes the union of all positive-dimensional integral subvarieties of $X_{\bar K}$ that are not of general type. Under the hypothesis that $X$ is of general type, \cite[Thm.~14.1]{O8} proves that $E(X)$ is a proper closed subset, descending to $K$.

\begin{theorem}[{\cite[Theorem~C(i)]{O8}}]\label{thm:C}
Let $K$ be a finitely generated field of characteristic zero. Let $X/K$ be geometrically integral, projective and of general type, and put $U=X\setminus E(X)$. Then $U(K')$ is finite for every finitely generated extension $K'/K$.
\end{theorem}

\begin{corollary}[weak Bombieri--Lang]\label{cor:weakBL}
Under the hypotheses of Theorem~\ref{thm:C}, with $\dim X>0$, the set $X(K)$ is contained in a proper closed subset of $X$.
\end{corollary}

\begin{proof}
We have $X(K)\subseteq E(X)\cup U(K)$. Here $E(X)$ is proper and closed, and $U(K)$ is a finite set of closed points, which is proper and closed because $\dim X>0$. The union of two proper closed subsets of the irreducible space $X$ is proper.
\end{proof}

No smoothness of $X$ is required: Theorem~\ref{thm:C} is stated for projective, geometrically integral $X$. The proof of Theorem~\ref{thm:main} uses only Corollary~\ref{cor:weakBL}, for $d$-dimensional varieties over $K$.

\section{Coordinates over \texorpdfstring{$K$}{K}}

\begin{lemma}[normal form]\label{lem:normal}
Let $K\subset\R$ be a field and $S\subset\R^d$ a $K$-distance set not contained in any affine hyperplane. Then there are an affine bijection $\varphi\colon\R^d\to\R^d$ and a positive definite symmetric matrix $G\in M_d(K)$ such that, for all $P,P'\in S$,
\[
\varphi(S)\subseteq K^d \qquad\text{and}\qquad |P-P'|^2=q\bigl(\varphi(P)-\varphi(P')\bigr), \qquad\text{where } q(c)=c^{\mathsf T}Gc.
\]
\end{lemma}

\begin{proof}
Since $S$ spans $\R^d$ affinely, it contains affinely independent points $P_0,P_1,\dots,P_d$. Put $v_i=P_i-P_0$ for $1\le i\le d$. These vectors form a basis of $\R^d$.

For $x\in S$ write $x'=x-P_0$. Then $|x'|^2=|x-P_0|^2$, $|x'-v_i|^2=|x-P_i|^2$ and $|v_i|^2=|P_i-P_0|^2$, and all three are squares of elements of $K$. Expanding $|x'-v_i|^2=|x'|^2-2\,x'\cdot v_i+|v_i|^2$ therefore gives
\[
x'\cdot v_i=\tfrac12\bigl(|x'|^2+|v_i|^2-|x'-v_i|^2\bigr)\in K\qquad(1\le i\le d).
\]
Taking $x=P_j$ (so $x'=v_j$) shows that the Gram matrix $G=(v_i\cdot v_j)_{i,j}$ has entries in $K$. It is positive definite because the $v_i$ are linearly independent.

Define $\varphi(x)=c$ by $x-P_0=\sum_k c_kv_k$. This is an affine bijection. Taking inner products with $v_i$ gives $Gc=(x'\cdot v_i)_i\in K^d$, so $c=G^{-1}(x'\cdot v_i)_i\in K^d$. Finally, for $x,y\in S$,
\[
|x-y|^2=\Bigl|\sum_k(\varphi(x)_k-\varphi(y)_k)v_k\Bigr|^2=q\bigl(\varphi(x)-\varphi(y)\bigr).\qedhere
\]
\end{proof}

For $d=2$ this is the Kemnitz normal form \cite[Lemma~3.4]{SdZ10} written in a Gram basis. The Gram basis avoids the square root $\sqrt{k}$.

\section{The conformal quadric}\label{sec:quadric}

Let $k$ be a field of characteristic $0$ and $q$ a nondegenerate quadratic form on $k^d$ with symmetric bilinear form $b$, so that $b(u,u)=q(u)$. On $k^{d+2}$, with coordinates $X=(s,w,t)$ and $w\in k^d$, put
\[
F(s,w,t)=q(w)-st,\qquad B\bigl((s,w,t),(s',w',t')\bigr)=b(w,w')-\tfrac12(st'+s't),
\]
so that $B(X,X)=F(X)$. The form $B$ is nondegenerate: its matrix is the block sum of the matrix of $b$ and $\bigl(\begin{smallmatrix}0&-1/2\\-1/2&0\end{smallmatrix}\bigr)$. Hence $Q=\{F=0\}\subset\PP^{d+1}$ is a smooth quadric of dimension $d$. By adjunction, $K_Q=\cO_Q(-d-2+2)=\cO_Q(-d)$.

Define
\[
\iota\colon\A^d\to Q,\quad c\mapsto[q(c):c:1];\qquad p_0=[1:0:0];\qquad p_a=\iota(a)\ (a\in k^d),
\]
\[
\ell_0=t,\qquad \ell_a(s,w,t)=s-2b(w,a)+q(a)\,t,\qquad T_a=Q\cap\{\ell_a=0\},\quad T_0=Q\cap\{t=0\}.
\]

\begin{lemma}\label{lem:quadric}
\begin{itemize}
\item[(i)] $\iota$ is an isomorphism of $\A^d$ onto $Q\setminus T_0$, and $\ell_a(\iota(c))=q(c-a)$ for all $c$.
\item[(ii)] For every $X$, $B(p_a,X)=-\tfrac12\ell_a(X)$ and $B(p_0,X)=-\tfrac12\ell_0(X)$. Hence $T_a$ (resp.\ $T_0$) is the section of $Q$ by its tangent hyperplane at $p_a$ (resp.\ $p_0$).
\item[(iii)] $B(p_a,p_{a'})=-\tfrac12q(a-a')$, $B(p_0,p_a)=-\tfrac12$, and $B(p,p)=0$ for $p\in Q$.
\end{itemize}
\end{lemma}

\begin{proof}
(i) On $Q\setminus T_0$ we may take $t=1$, and then $s=q(w)$. Hence $[s:w:t]\mapsto w/t$ is inverse to $\iota$. Also
\[
\ell_a(q(c),c,1)=q(c)-2b(c,a)+q(a)=q(c-a).
\]

(ii) Directly,
\[
B\bigl((q(a),a,1),(s,w,t)\bigr)=b(a,w)-\tfrac12\bigl(q(a)t+s\bigr)=-\tfrac12\ell_a(s,w,t),
\]
and $B((1,0,0),(s,w,t))=-\tfrac12t$. The tangent hyperplane of $Q$ at $p$ is $\{B(p,\cdot)=0\}$.

(iii) Put $X=p_{a'}$ in (ii) and use (i). The value $B(p_0,p_a)=-\frac12\cdot 1$ follows from (ii) as well.
\end{proof}

Points of $Q(\bar k)$ are isotropic lines of $B$. From now on $p_1,\dots,p_n$ denote $p_{a_1},\dots,p_{a_n}$, with $T_j$ and $\ell_j$ the corresponding sections and linear forms, while $p_0$, $T_0$ and $\ell_0$ are as above. For $J\subseteq\{0,\dots,n\}$ let
\[
\Gram_J=\bigl(B(p_i,p_j)\bigr)_{i,j\in J},
\]
using the representatives $(q(a),a,1)$ and $(1,0,0)$. Its entries are those of Lemma~\ref{lem:quadric}(iii), so $\Gram_J$ has entries in $k$.

\begin{lemma}[transversality]\label{lem:transv}
Let $J\subseteq\{0,\dots,n\}$ and $x\in\bigcap_{j\in J}T_j(\bar k)$. Choose a linear form $\lambda$ with $\lambda(x)\ne0$.
\begin{itemize}
\item[(a)] If $\det\Gram_J\neq0$, the local equations $\ell_j/\lambda$ $(j\in J)$ of the $T_j$ at $x$ have linearly independent differentials in $T^*_xQ$. In particular each $T_j$ is smooth at $x$, and the $T_j$ meet transversally at $x$.
\item[(b)] If $\det\Gram_J\ne0$ and $|J|=d+1$, then $\bigcap_{j\in J}T_j=\emptyset$.
\item[(c)] For a single $j$: $T_j$ is singular only at its vertex $p_j$.
\end{itemize}
\end{lemma}

\begin{proof}
Let $\hat x\in\bar k^{d+2}$ represent $x$. The tangent space to the affine cone $\hat Q$ at $\hat x$ is the hyperplane $W=\{v:B(\hat x,v)=0\}$, which contains $\hat x$, and $T_xQ=W/\bar k\hat x$.

For $j\in J$ we have $\ell_j(\hat x)=0$. Hence the differential of $\ell_j/\lambda$ at $x$ is the linear form $v\mapsto\ell_j(v)/\lambda(\hat x)$ on $W$. This form vanishes on $\hat x$ and so descends to $W/\bar k\hat x$. Consequently, the differentials are dependent if and only if some combination $\sum_{j\in J}\mu_j\ell_j$ with $\mu\ne0$ vanishes on $W$. That happens if and only if
\[
\sum_{j\in J}\mu_j\ell_j=\nu\,B(\hat x,\cdot)\qquad\text{for some }\nu\in\bar k.
\]
By Lemma~\ref{lem:quadric}(ii), $\ell_j=-2B(\hat p_j,\cdot)$. Nondegeneracy of $B$ turns the displayed identity into $\sum_j\mu_j\hat p_j=-\tfrac{\nu}{2}\hat x$.

Pair both sides with $\hat p_i$ for $i\in J$. On the right, $B(\hat p_i,\hat x)=-\tfrac12\ell_i(\hat x)=0$ because $x\in T_i$. Hence $\sum_j B(\hat p_i,\hat p_j)\mu_j=0$ for all $i\in J$, that is, $\Gram_J\mu=0$ with $\mu\neq0$, and $\det\Gram_J=0$. This proves (a).

(b) follows from (a), because $d+1$ independent covectors cannot exist on the $d$-dimensional space $T^*_xQ$.

(c) Apply the argument of (a) with $J=\{j\}$. The differential vanishes if and only if $\mu\hat p_j=-\frac\nu2\hat x$ with $\mu\ne0$, that is, if and only if $x=p_j$.
\end{proof}

\begin{definition}\label{def:G}
The points $a_1,\dots,a_n\in k^d$ satisfy \emph{(G)} if $\det\Gram_J\neq0$ for every $J\subseteq\{0,1,\dots,n\}$ with $2\le|J|\le d+1$.
\end{definition}

\begin{lemma}[meaning of (G)]\label{lem:G}
Assume (G).
\begin{itemize}
\item[(a)] For $i\ne j$, $p_i\notin T_j$; in particular $q(a_i-a_j)\ne0$, so the $a_j$ are distinct.
\item[(b)] Every point of $Q$ lies on at most $d$ of the $T_j$.
\item[(c)] Let $x\in Q$ be different from $p_0,\dots,p_n$. Then the $T_j$ through $x$ are smooth at $x$ and transversal there.
\item[(d)] Let $k\subset\R$ and let $q$ be positive definite. Then (G) defines the complement of the zero set of a nonzero polynomial on $(\R^d)^n$.
\item[(e)] If $d=2$, $k\subset\R$ and $q$ is positive definite, (G) holds for all distinct $a_1,\dots,a_n$.
\end{itemize}
\end{lemma}

\begin{proof}
(a) For $J=\{i,j\}$, $\det\Gram_J=-B(p_i,p_j)^2$. Hence $B(p_i,p_j)\ne0$, which means $p_i\notin T_j$ by Lemma~\ref{lem:quadric}(ii).

(b) If $x$ lay on $d+1$ of the $T_j$, Lemma~\ref{lem:transv}(b) would be contradicted.

(c) If $x$ lies on at least two of the $T_j$, apply Lemma~\ref{lem:transv}(a). If it lies on exactly one, apply Lemma~\ref{lem:transv}(c).

(d) Each $\det\Gram_J$ is a polynomial in the coordinates of the $a_j$. It remains to show that none is identically zero. Since $(\R^d,q)$ is a Euclidean space, it contains $d+1$ points with all mutual $q$-distances equal to $1$. Place the points $a_j$ ($j\in J\setminus\{0\}$) at $m=|J\setminus\{0\}|\le d+1$ of them, and let $\mathbf{1}$ be the all-ones vector of length $m$. Then $\Gram_J$ equals $-\frac12(\mathbf J_m-I_m)$ if $0\notin J$, and $\bigl(\begin{smallmatrix}0&-\frac12\mathbf{1}^{\mathsf T}\\ -\frac12\mathbf{1}&-\frac12(\mathbf J_m-I_m)\end{smallmatrix}\bigr)$ if $0\in J$. Here $\mathbf J_m$ is the all-ones matrix.

The matrix $M=\mathbf J_m-I_m$ has eigenvalue $m-1$ on $\mathbf{1}$ and eigenvalue $-1$ with multiplicity $m-1$. Hence $\det M=(-1)^{m-1}(m-1)$, which is nonzero for $m\ge2$. For $m\ge2$ we also have $M^{-1}\mathbf{1}=\mathbf{1}/(m-1)$, so
\[
\det\begin{pmatrix}0&\mathbf{1}^{\mathsf T}\\ \mathbf{1}&M\end{pmatrix}=-\det M\cdot\mathbf{1}^{\mathsf T}M^{-1}\mathbf{1}=(-1)^m m\neq0.
\]
For $m=1$ this determinant is $\det\bigl(\begin{smallmatrix}0&1\\1&0\end{smallmatrix}\bigr)=-1$. Thus each minor is a nonzero polynomial, and so is their product, whose nonvanishing defines (G).

(e) For $d=2$ we need $2\le|J|\le3$. Write $x_{ij}=q(a_i-a_j)>0$. The minors are:
\[
\begin{aligned}
&-\tfrac14x_{ij}^2\ \ (J=\{i,j\}),&&-\tfrac14\ \ (J=\{0,j\}),\\
&-\tfrac18\cdot 2x_{ij}x_{jl}x_{il}\ \ (J=\{i,j,l\}),\qquad&&-\tfrac18\cdot2x_{ij}\ \ (J=\{0,i,j\}).
\end{aligned}
\]
The last two use $\det\bigl(\begin{smallmatrix}0&x&y\\x&0&z\\y&z&0\end{smallmatrix}\bigr)=2xyz$ and $\det\bigl(\begin{smallmatrix}0&1&1\\1&0&x\\1&x&0\end{smallmatrix}\bigr)=2x$. All four are nonzero.
\end{proof}

For real points, the minors with $0\notin J$ are, up to sign, determinants of Euclidean squared-distance matrices. Those with $0\in J$ are Cayley--Menger determinants, which are nonzero exactly when the points are affinely independent.

\section{The cover}\label{sec:cover}

Fix $k$ of characteristic $0$, $d\ge2$, $q$ nondegenerate, and $a_1,\dots,a_n\in k^d$ satisfying (G) with $n\ge d$. Put $g_j(c)=q(c-a_j)\in k[c]$. By Lemma~\ref{lem:quadric}(i), $g_j=\ell_j/\ell_0$ on $\A^d=Q\setminus T_0$. Let $A=k[c][r_1,\dots,r_n]/(r_j^2-g_j)$, so $V=\Spec A$. The algebra $A$ is a free $k[c]$-module with basis $\{r^\varepsilon:\varepsilon\in\{0,1\}^n\}$.

\begin{lemma}[Kummer]\label{lem:kummer}
For every nonempty $J\subseteq\{1,\dots,n\}$, the product $\prod_{j\in J}g_j$ is not a square in $\bar k(c)$. Hence $A\otimes_k\bar k$ is a domain whose fraction field $L_{\bar k}=\bar k(c)(\sqrt{g_1},\dots,\sqrt{g_n})$ has degree $2^n$ over $\bar k(c)$.
\end{lemma}

\begin{proof}
First, $g_j$ is squarefree in $\bar k[c]$. Indeed, $g_j$ is a nondegenerate quadratic form of rank $d\ge2$ in $u=c-a_j$, and a degree-$2$ polynomial that is not squarefree is a constant times a square of a linear form, which has rank $1$.

Let $Y$ be an irreducible component of $\{g_j=0\}$. Then $\dim Y=d-1$ and $\operatorname{ord}_Y g_j=1$. For $i\ne j$, $Y\not\subseteq\{g_i=0\}$. Otherwise $Y\subseteq T_i\cap T_j$, which has dimension $\le d-2$ because $T_i$ and $T_j$ are transversal (Lemma~\ref{lem:transv}(a) with $J=\{i,j\}$, using (G)). Hence, for $j\in J$, $\operatorname{ord}_Y\prod_{i\in J}g_i=1$ is odd, and the product is not a square.

By Kummer theory (the characteristic is not $2$), $[\bar k(c)(\sqrt{g_1},\dots,\sqrt{g_n}):\bar k(c)]=2^n$. The algebra $A\otimes\bar k(c)=\bar k(c)[r]/(r_j^2-g_j)$ has dimension $2^n$ and surjects onto this field, so it is that field. Finally, $A\otimes_k\bar k$ is free over $\bar k[c]$, so it embeds in $A\otimes\bar k(c)$ and is a domain.
\end{proof}

\begin{lemma}\label{lem:V}
$V_{\bar k}$ is normal. Its singular points are the $n2^{n-1}$ points with
\[
c=a_j,\qquad r_j=0,\qquad r_i^2=q(a_j-a_i)\ (i\ne j),
\]
and each of them is an ordinary double point. Consequently $V$ is geometrically integral and normal.
\end{lemma}

\begin{proof}
The Jacobian matrix of $(r_j^2-g_j)_j$ with respect to $(c,r)$ is $\bigl(-\nabla g_j\ \big|\ 2r_j\delta_{jl}\bigr)$. Fix a point $(c,r)$ of $V_{\bar k}$ and let $J=\{j:r_j=0\}$, so that $g_j(c)=0$ for $j\in J$.

The rows with $j\notin J$ have the nonzero entry $2r_j$ in the column of $r_j$, and every other row is zero in that column. Hence the Jacobian has rank $n$ if and only if the vectors $\nabla g_j(c)$, $j\in J$, are linearly independent.

On $\A^d$ the function $g_j$ is a local equation of $T_j$ (Lemma~\ref{lem:quadric}(i)). So for $|J|\ge2$ independence holds by Lemma~\ref{lem:transv}(a). For $J=\{j\}$ we have $\nabla g_j(c)=2G(c-a_j)$ (with $G$ the matrix of $q$), which vanishes if and only if $c=a_j$.

So the singular points are those with $c=a_j$ and $r_j=0$. Then $r_i^2=q(a_j-a_i)$, which is nonzero for $i\neq j$ by Lemma~\ref{lem:G}(a). That gives $2^{n-1}$ sign choices for each $j$.

Near such a point, every $r_i$ with $i\ne j$ is a unit. The equation $r_i^2=g_i$ then defines $r_i$ as a formal (étale) function of $c$. So the singularity is that of $\{r_j^2=q(c-a_j)\}\subset\A^{d+1}$. Its tangent cone is the nondegenerate quadric $r_j^2-q(u)$ in $d+1$ variables, so it is an ordinary double point.

$A_{\bar k}$ is a complete intersection, of dimension $d$ because it is finite over $\bar k[c]$. Hence it is Cohen--Macaulay and satisfies $S_2$. Its singular locus is finite and $d\ge2$, so it satisfies $R_1$. By Serre's criterion it is normal. Normality descends to $A$ by faithfully flat descent. Integrality follows from Lemma~\ref{lem:kummer}.
\end{proof}

Let $L=\operatorname{Frac}(A)$, which is a function field over $k(Q)=k(c)$, and let $\pi\colon X\to Q$ be the normalization of $Q$ in $L$. Then $X$ is a normal integral projective $k$-variety and $\pi$ is finite.

The extension $L/k(Q)$ is generated by $\sqrt{\ell_j/\ell_0}$ $(1\le j\le n)$. For any $m\in\{0,\dots,n\}$ it is also generated by $\sqrt{\ell_j/\ell_m}$ $(j\ne m)$: for $m\ge1$,
\[
\sqrt{\ell_j/\ell_m}=\sqrt{\ell_j/\ell_0}\Big/\sqrt{\ell_m/\ell_0}\qquad\text{and}\qquad \sqrt{\ell_0/\ell_m}=1\Big/\sqrt{\ell_m/\ell_0}.
\]

\begin{proposition}\label{prop:X}
\begin{itemize}
\item[(i)] $X$ is geometrically integral, and $X_{\bar k}$ is the normalization of $Q_{\bar k}$ in $L_{\bar k}$.
\item[(ii)] $\pi^{-1}(\iota(\A^d))=V$.
\item[(iii)] $X_{\bar k}$ is smooth except for $(n+1)2^{n-1}$ ordinary double points, $2^{n-1}$ over each $p_j$ $(0\le j\le n)$.
\item[(iv)] $X$ is Gorenstein, $\pi$ is étale over $Q\setminus\bigcup_jT_j$, and $2K_X\sim\pi^*\bigl(2K_Q+\sum_{j=0}^nT_j\bigr)=\pi^*\cO_Q(n+1-2d)$.
\end{itemize}
\end{proposition}

\begin{proof}
We first describe $X$ locally. Let $x\in Q(\bar k)$ and $J(x)=\{j:x\in T_j\}$. By Lemma~\ref{lem:G}(b), $|J(x)|\le d<n+1$, so there is $m\notin J(x)$. On the affine open set $W_m=Q\setminus T_m$, the functions $h_j=\ell_j/\ell_m$ $(j\ne m)$ are regular. Put
\[
B_m=\cO(W_m)[z_j:j\ne m]\big/(z_j^2-h_j).
\]
This is a finite free $\cO(W_m)$-algebra of rank $2^n$ with fraction field $L$; the Kummer argument of Lemma~\ref{lem:kummer} applies verbatim.

We repeat the Jacobian argument of Lemma~\ref{lem:V} on $W_m\times\A^n$. At a point over $y\in W_m$ we have $z_j=0$ exactly for $j\in J(y)$. So $\Spec B_m$ is smooth at that point if and only if the differentials $dh_j(y)$, $j\in J(y)$, are independent. By Lemma~\ref{lem:G}(c) and Lemma~\ref{lem:transv}(c), this fails only when $y=p_j$ for some $j\ne m$.

At $p_j$ the only $h_i$ vanishing is $h_j$ (Lemma~\ref{lem:G}(a)). Here $h_j=g\cdot e$, where $g$ is the local equation of $T_j$ in the chart of Lemma~\ref{lem:vertex} below and $e$ is a unit. So the singularity is that of $z^2=e\,g$, whose tangent cone $z^2-e(p_j)\,q'(u)$ is a nondegenerate quadric in $d+1$ variables: an ordinary double point.

Hence $\Spec B_m$ is a complete intersection with isolated singularities, so it is normal (Serre's criterion as before). Therefore $\pi^{-1}(W_m)=\Spec B_m$.

The points of $\Spec B_m$ over $p_j$ ($j\ne m$) have $z_j=0$ and $z_i=\pm\sqrt{h_i(p_j)}\ne0$ for the other $n-1$ indices $i\neq m,j$. That gives $2^{n-1}$ points. As the $W_m$ cover $Q$, (iii) follows. The same computation over $\bar k$ proves the normality claim in (i).

(i) Normalization commutes with the separable base change $k\to\bar k$. So $X_{\bar k}$ is normal and finite over $Q_{\bar k}$, with function ring $L\otimes_k\bar k$. This ring is a localization of the domain $A\otimes_k\bar k$ (Lemma~\ref{lem:kummer}), so $X_{\bar k}$ is integral.

(ii) $\pi^{-1}(\iota(\A^d))$ is the spectrum of the integral closure of $k[c]$ in $L$. The ring $A$ is normal (Lemma~\ref{lem:V}), finite over $k[c]$, and has fraction field $L$, so it is that integral closure.

(iv) Locally $X$ is the complete intersection $\Spec B_m$, so it is Gorenstein and $K_X$ is Cartier. Over $Q\setminus\bigcup T_j$ all $h_j$ are units, and $z_j^2=h_j$ is étale.

Let $Y$ be a component of $T_j$. At its generic point, $h_j$ is a uniformizer and the other $h_i$ are units. Hence every prime divisor $E$ of $X$ over $Y$ has ramification index $2$, and $\pi^*T_j=2\sum_{E\to T_j}E$. On the smooth locus $X^\circ$, whose complement is finite, Hurwitz's formula for the finite separable morphism $\pi|_{X^\circ}$ of smooth varieties reads $K_{X^\circ}=\pi^*K_Q+R$ with $R=\sum_{E}(e_E-1)E$. (Locally $\pi^*(dh\wedge du_2\wedge\dots)=2z\,dz\wedge du_2\wedge\dots$.) Here $R=\tfrac12\pi^*\sum_jT_j$.

Both sides are Cartier divisor classes on the normal variety $X$ and agree off a closed subset of codimension $\ge2$, so the equality extends to $X$. Finally $K_Q=\cO_Q(-d)$ and $T_j\in|\cO_Q(1)|$.
\end{proof}

\begin{lemma}[charts at the vertices]\label{lem:vertex}
\begin{itemize}
\item[(a)] At $p_j$ $(j\ge1)$, the chart $\iota$ with coordinate $u=c-a_j$ gives the local equation $\ell_j/\ell_0=q(u)$ for $T_j$.
\item[(b)] At $p_0$, the chart $\A^d\to Q$, $w\mapsto[1:w:q(w)]$, is an isomorphism onto $Q\cap\{s\ne0\}$, and it gives the local equation $\ell_0/s=q(w)$ for $T_0$.
\end{itemize}
In both cases the local equation of $T_j$ at $p_j$ is a nondegenerate quadratic form in $d$ variables.
\end{lemma}

\begin{proof}
(a) is Lemma~\ref{lem:quadric}(i). For (b): on $s=1$ the quadric reads $t=q(w)$, and $\ell_0=t$.
\end{proof}

\begin{proposition}[general type]\label{prop:gt}
If $n\ge2d$, then $K_X$ is ample. Let $\mu\colon\tilde X\to X_{\bar k}$ be the blow-up of the singular points. Then $\tilde X$ is a smooth projective variety, $K_{\tilde X}=\mu^*K_X+(d-2)\sum_iE_i$, and $K_{\tilde X}$ is big. Thus $X$ is of general type in the sense of \cite[\S1.3]{O8}.
\end{proposition}

\begin{proof}
$\cO_Q(n+1-2d)$ is ample because $n+1-2d\ge1$. The pull-back of an ample bundle by a finite morphism is ample, so $2K_X$ is ample, and hence so is $K_X$.

The blow-up of an ordinary double point is computed in Lemma~\ref{lem:A1} of the Appendix. It is smooth, and its exceptional divisor $E_i$ satisfies $K_{\tilde X}=\mu^*K_X+(d-2)E_i$ locally.

The divisor $\mu^*K_X$ is big: $h^0(\tilde X,m\mu^*K_X)=h^0(X,mK_X)$, which grows like $m^d$. Adding the effective divisor $(d-2)\sum E_i$ keeps it big.
\end{proof}

\begin{proof}[Proof of Theorem~\ref{thm:geom}]
(a) is Lemmas~\ref{lem:kummer} and~\ref{lem:V}. (b) is Proposition~\ref{prop:X}. (c) is Propositions~\ref{prop:X}(iv) and~\ref{prop:gt}. (d) is Lemma~\ref{lem:G}(e).
\end{proof}

\section{Proof of Theorem~\ref{thm:main}}\label{sec:proof}

Suppose, for a contradiction, that no nonzero polynomial vanishes on $S$, that is, $S$ is Zariski dense in $\R^d$. Then $S$ lies in no affine hyperplane.

By Lemma~\ref{lem:normal} we may replace $S$ by $\varphi(S)\subseteq K^d$. Then $|P-P'|^2=q(P-P')$ with $q$ positive definite over $K$, and $S$ is still Zariski dense because $\varphi$ is an affine bijection.

Put $n=2d$. By Lemma~\ref{lem:prod}, $S^n$ is Zariski dense in $(\R^d)^n$. By Lemma~\ref{lem:G}(d), (G) is the nonvanishing of a nonzero polynomial. Hence there are $A_1,\dots,A_n\in S$ satisfying (G). Build $V$ and $X$ over $k=K$ from $q$ and $a_j=A_j$.

For $P\in S$ put $r_j(P)=|P-A_j|$. This lies in $K$ because $S$ is a $K$-distance set, and $r_j(P)^2=q(P-A_j)$. Thus $P\mapsto(P,r(P))$ is an injective map $S\to V(K)\subseteq X(K)$, by Proposition~\ref{prop:X}(ii).

By Proposition~\ref{prop:gt} and Corollary~\ref{cor:weakBL}, $X(K)\subseteq Z$ for some proper closed $Z\subsetneq X$. Since $\pi$ is finite, $\pi(Z)$ is closed of dimension $\dim Z<d$, so $\iota^{-1}(\pi(Z))$ is a proper closed subset of $\A^d_K$. It is therefore contained in $\{h=0\}$ for some nonzero $h\in K[c]$. Since $\pi(P,r(P))=\iota(P)$, every $P\in S$ satisfies $h(P)=0$. This contradicts the Zariski density of $S$.

Hence a nonzero polynomial vanishes on $S$. In the original coordinates, $f=h\circ\varphi$ is a nonzero real polynomial vanishing on $S$. By Lemma~\ref{lem:nowhere}, $S$ is nowhere dense. \qed

\begin{proof}[Proof of Corollary~\ref{cor:212}]
Take $d=2$ and $K=\Q$ in Theorem~\ref{thm:main}. Then $S\subseteq\{f=0\}$ for some nonzero $f$, so $S$ is not dense. Write $\{f=0\}$ as a finite union of lines, circles and a real algebraic curve $C$ with no line or circle component. By \cite[Thm.~2.1]{SdZ10}, $S\cap C$ is finite.

Suppose $S$ is infinite. Then some line or circle contains infinitely many points of $S$, and \cite[Thm.~2.2]{SdZ10} gives the bounds $4$ and $3$.
\end{proof}

By Lemma~\ref{lem:G}(e), in the plane the proof works with \emph{any} four distinct points of $S$ in place of a generic choice.

\section{Complements}\label{sec:compl}

\begin{proposition}[sharpness]\label{prop:sharp}
\begin{itemize}
\item[(a)] For $d=1$ the conclusion fails: $\Q\subset\R$ is dense.
\item[(b)] Finite generation cannot be dropped. Let $K_\infty=\Q(\sqrt m:m\in\mathbb N)$, a countable algebraic field. Then $\Q^d$ is a dense $K_\infty$-distance set in every $\R^d$.
\item[(c)] Requiring only the \emph{squared} distances to lie in $K$ does not suffice: $\Q^d$ has rational squared distances.
\end{itemize}
\end{proposition}

\begin{proof}
For $x,y\in\Q^d$, $|x-y|=\sqrt{u/v}=\sqrt{uv}/v$ with $u,v\in\mathbb N$, which lies in $K_\infty$.
\end{proof}

\begin{corollary}[spheres and planes]\label{cor:spheres}
Let $K\subset\R$ be finitely generated, $S\subset\R^d$ a $K$-distance set, and $\Sigma\subset\R^d$ an affine $m$-plane or a round $m$-sphere with $2\le m\le d$. Then $S\cap\Sigma$ is contained in a proper real algebraic subset of $\Sigma$.
\end{corollary}

\begin{proof}
An $m$-plane is isometric to $\R^m$, so Theorem~\ref{thm:main} applies with $d=m$.

For a sphere, we may assume some $P_0\in S\cap\Sigma$. Let $\sigma(x)=P_0+(x-P_0)/|x-P_0|^2$ be the inversion. Then
\[
|\sigma(x)-\sigma(y)|=\frac{|x-y|}{|x-P_0|\,|y-P_0|}\in K\qquad (x,y\in S\setminus\{P_0\}),
\]
as in \cite[Lemma~3.3]{SdZ10}. The inversion $\sigma$ restricts to a biregular map from $\Sigma\setminus\{P_0\}$ onto an $m$-plane $\Pi$. If $S\cap\Sigma$ were Zariski dense in $\Sigma$, then $\sigma(S\cap\Sigma\setminus\{P_0\})$ would be a Zariski dense $K$-distance set in $\Pi$, contradicting the plane case.
\end{proof}

\begin{remark}[no line--circle structure for $d\ge3$]\label{rem:d3}
For $d\ge3$ the conclusion of Theorem~\ref{thm:main} cannot be sharpened to a Solymosi--de Zeeuw structure. In $\R^3$, take an infinite set $T\subset\Q$ such that $t^2+\rho^2$ is a rational square for every $t\in T$, which exists by the Pythagorean parametrization. Take also an infinite rational distance subset $\Theta$ of the circle $\{(0,\rho\cos\theta,\rho\sin\theta)\}$, $\rho\in\Q$: its chords are $2\rho|\sin\frac{\theta-\theta'}2|$, rational for half-angles at rational points of the unit circle. Then $(T\times\{0\}^2)\cup\Theta$ is an infinite rational distance set with infinitely many points on a line and on a circle in another plane.

Qiu \cite{Qiu26} constructs infinite rational distance sets in $\R^d$ in affine general position. They lie on algebraic curves other than lines and circles; for $d=3$ the curve is rational. Both examples are curves, as Theorem~\ref{thm:main} and Corollary~\ref{cor:spheres} allow. Whether every rational distance set in $\R^d$ lies on a finite union of curves remains open. Corollary~\ref{cor:spheres} settles this for its intersections with planes and spheres.
\end{remark}

\section{Complements in the plane}\label{sec:planar}

\subsection{Pasten's hypothesis}
Pasten \cite[Conj.~1]{Pas17} formulates $abc$ for a number field $L$ as follows. For every $\epsilon>0$ and all distinct $b_1,\dots,b_M\in L$, all but finitely many $\alpha\in L$ satisfy
\[
(M-2-\epsilon)\,h(\alpha)<\sum_{j=1}^MN^{(1)}_S(\alpha-b_j),
\]
where $N^{(1)}_S(\beta)=\frac1{[L:\Q]}\sum_{\mathfrak p\notin S}\min\{1,v^+_{\mathfrak p}(\beta)\}\log N\mathfrak p$. His Theorem~8.1 uses this for the fields $L=\Q(\sqrt k,i)$.

\begin{lemma}\label{lem:pasten}
For every number field $L$, \cite[Conj.~1]{Pas17} follows from \cite[Theorem~A]{O8}, applied to $X=\PP^1_L$, $D=\sum_j[b_j]$, $r=1$. It also follows from \cite[Theorem~B]{O2}, applied to $F=\prod_j(X-b_jY)$.
\end{lemma}

\begin{proof}
Fix the finite set $S$ and choose $S_0\supseteq S$ containing the primes at which some $b_j$ is non-integral or two $b_j$ are congruent.

For $\alpha\in L$ and a prime $w\notin S_0$ we have $\alpha\bmod w\in D$ exactly when $\alpha$ is $w$-integral and $\alpha\equiv b_j\pmod w$ for some $j$. Such a $w$ contributes $\frac{\log\#\kappa(w)}{[L:\Q]}$ to the term $N^{(1)}_S(\alpha-b_j)$ on the right. Hence
\[
N^{(1)}_{S_0}(D,\alpha)\le\sum_jN^{(1)}_S(\alpha-b_j).
\]
Since $K_{\PP^1}+D=\cO(M-2)$, \cite[Thm.~A]{O8} with tolerance $\epsilon/2$ gives
\[
(M-2)h(\alpha)\le d(L)+N^{(1)}_{S_0}(D,\alpha)+\tfrac\epsilon2h(\alpha)+C
\]
for $\alpha$ outside a finite set $Z$. Therefore
\[
(M-2-\epsilon)h(\alpha)<\sum_jN^{(1)}_S(\alpha-b_j)\qquad\text{as soon as }\tfrac\epsilon2h(\alpha)>d(L)+C.
\]
By Northcott's theorem in the fixed field $L$, this excludes only finitely many $\alpha$.

The argument with \cite[Thm.~B]{O2} is identical, with $N^{(1)}_L(F,(\alpha:1))$ in place of $N^{(1)}_{S_0}(D,\alpha)$. The primes of $S_0$ contribute $O(1)$, and $h(F)$ and $\delta_L$ are fixed.
\end{proof}

\begin{corollary}
By \cite[Thm.~A]{O8} or \cite[Thm.~B]{O2}, every infinite rational distance set in $\R^2$ lies on a plane algebraic curve \cite[Thm.~8.1]{Pas17}. Hence the conclusions of Corollary~\ref{cor:212} hold \cite[Cor.~8.2]{Pas17}.
\end{corollary}

\subsection{Uniformity: Problems \#213 and \#130}
Ascher, Braune and Turchet \cite[Thm.~1.1]{ABT20} assume Lang's conjecture \cite[Conj.~2.2]{ABT20}: for every projective variety of general type over a number field $K$, $X(K)$ is not Zariski dense. They deduce that rational distance sets in general position have uniformly bounded size, where an $N$-point set is in general position if no $N-4$ of its points lie on a line and no $N-3$ on a circle. Corollary~\ref{cor:weakBL} gives their hypothesis over every number field and in every dimension.

\begin{corollary}\label{cor:213}
There is an absolute constant $N_0$ with the following property. No set of more than $N_0$ points in $\R^2$, with no three on a line and no four on a circle, has all pairwise distances rational, let alone integral. Consequently Erd\H{o}s Problem~\#213 has a negative answer for all $n>N_0$; Kreisel and Kurz \cite{KK08} give an example with $n=7$. In Problem~\#130 the clique number is bounded by $\max(N_0,6)$.
\end{corollary}

\begin{proof}
For $N\ge7$, a set with no three points collinear and no four concyclic is in the general position of \cite{ABT20}, because $N-4\ge3$ and $N-3\ge4$. A clique in the graph of \#130 is such a set with integral distances. The chromatic number question in \#130 is not addressed.
\end{proof}

\begin{remark}[consistency checks in the plane]\label{rem:checks}
For $d=2$, $Q_{\bar k}\cong\PP^1\times\PP^1$. Each $T_j$ is the pair of rulings through $p_j$, and $X_{\bar k}\cong(C_1\times C_2)/(\Z/2)^n$. Here $C_1$ and $C_2$ are the $(\Z/2)^n$-covers of $\PP^1$ branched over the $n+1$ points $\alpha_j$ (resp.\ $\beta_j$), with $\alpha_0=\beta_0=\infty$. The group acts diagonally, and $g(C_i)=1+2^{n-2}(n-3)$.

For $n=4$ this gives
\[
K_X^2=\frac{2(2g-2)^2}{2^n}=2^n\Bigl(\frac{n-3}{2}\Bigr)^2\cdot2=8,\qquad \#\Sing X=(n+1)2^{n-1}=40.
\]
The orbifold Euler characteristic gives $e(X)=\frac{1}{16}(64+5\cdot64)=24$, so the minimal resolution has $e=64$. Noether's formula gives $\chi(\cO)=6$, which agrees with the holomorphic Lefschetz count $\frac1{16}(16+5\cdot 64\cdot\frac14)$. Then $q=0$ and $p_g=5$.

Tao's model $\bar V\subset\PP^6$ is a complete intersection of four quadrics, with $\omega_{\bar V}=\cO(1)$, $K^2=16$ and $\chi(\cO_{\bar V})=8$. A local computation shows that its two singular points over the circular points are simple elliptic of degree $4$: the tangent cone is the cone over a smooth intersection of two quadrics in $\PP^3$. Resolving them gives $K^2=16-4-4=8$ and $\chi=8-2=6$, matching the birational invariants of the minimal model above. 
\end{remark}

\appendix
\section{Standard facts}

\begin{lemma}\label{lem:A1}
Let $Y=\{z^2=e\cdot g(u)\}\subset\A^{d+1}$ with $d\ge2$. Suppose $g$ vanishes to order $2$ at $0$ with nondegenerate quadratic part, and $e(0)\neq0$. Then the blow-up $\tilde Y\to Y$ at $0$ is smooth near the exceptional divisor $E$, which is a smooth quadric in $\PP^d$, and $K_{\tilde Y}=\mu^*K_Y+(d-2)E$.
\end{lemma}

\begin{proof}
Let $\beta\colon\mathrm{Bl}_0\A^{d+1}\to\A^{d+1}$ be the blow-up, with exceptional divisor $F\cong\PP^d$, so that $K_{\mathrm{Bl}}=\beta^*K_{\A^{d+1}}+dF$. Since $Y$ has multiplicity $2$ at $0$, $\beta^*Y=\tilde Y+2F$. The strict transform meets $F$ in the projectivized tangent cone $\{z^2=e(0)q_2(u)\}\subset\PP^d$, a smooth quadric. Checking in the standard charts, $\tilde Y$ is smooth along it. Adjunction gives
\[
K_{\tilde Y}=(K_{\mathrm{Bl}}+\tilde Y)|_{\tilde Y}=\bigl(\beta^*(K_{\A^{d+1}}+Y)+(d-2)F\bigr)|_{\tilde Y}=\mu^*K_Y+(d-2)E.\qedhere
\]
\end{proof}

\begin{lemma}\label{lem:prod}
If $S\subseteq\R^d$ is Zariski dense, then $S^n$ is Zariski dense in $(\R^d)^n$.
\end{lemma}

\begin{proof}
We use induction on $n$. Let $f(x,y)$ vanish on $S\times S^{n-1}$. For fixed $y\in S^{n-1}$, $f(\cdot,y)$ vanishes on $S$ and is therefore the zero polynomial. So every coefficient of $f$, viewed as a polynomial in $x$, vanishes on $S^{n-1}$, and by induction it is zero.
\end{proof}

\begin{lemma}\label{lem:nowhere}
If $0\neq f\in\R[x_1,\dots,x_d]$, then $\{f=0\}$ is closed with empty interior. Hence every subset of it is nowhere dense.
\end{lemma}

\begin{proof}
A polynomial vanishing on a box $I_1\times\dots\times I_d$ of infinite intervals is zero, by induction on $d$ as in Lemma~\ref{lem:prod}.
\end{proof}

\end{document}